\documentclass[11pt,reqno]{amsart}
\usepackage[a4paper,hmargin=29mm,vmargin=27mm]{geometry}
\usepackage{amsmath,amssymb,amsthm}
\usepackage{xcolor}
\usepackage[hidelinks]{hyperref}
\newtheorem{theorem}{Theorem}[section]
\newtheorem{corollary}[theorem]{Corollary}
\newtheorem{lemma}[theorem]{Lemma}
\newtheorem{proposition}[theorem]{Proposition}
\theoremstyle{definition}
\newtheorem{example}[theorem]{Example}
\newtheorem*{problem}{Problem}
\newcommand{\E}{\mathbb E}
\newcommand{\T}{\mathbb T}
\newcommand{\Dnorm}{\mathsf D}
\newcommand{\Cnorm}{\mathsf C}
\newcommand{\Rnorm}{\mathsf R}
\newcommand{\Snorm}{\mathsf S}
\newcommand{\id}{\mathrm{id}}
\newcommand{\tr}{\operatorname{tr}}
\newcommand{\dist}{\operatorname{dist}}
\newcommand{\olsp}{\overline{\operatorname{span}}}
\title[Cotype 2 for noncommutative Hardy quotients]{Cotype \(2\) for Hardy quotients of noncommutative \(L^1\)-spaces}
\author[Y. Gao]{Yi Gao}
\address[Yi Gao]{Institute for Advanced Study in Mathematics, Harbin Institute of Technology, Harbin, 150001, China}
\email{\href{mailto:yi.gao@stu.hit.edu.cn}{\textcolor{blue}{yi.gao@stu.hit.edu.cn}}}
\author[J. Huang]{Jinghao Huang}
\address[Jinghao Huang]{Institute for Advanced Study in Mathematics, Harbin Institute of Technology, Harbin, 150001, China}
\email{\href{mailto:jinghao.huang@hit.edu.cn}{\textcolor{blue}{jinghao.huang@hit.edu.cn}}}
\thanks{Jinghao Huang was supported by the NNSF of China (Nos.~12031004, 12301160, 12471134 and 12671159).}
\author[R. Xu]{Ran Xu}
\address[Ran Xu]{Institute for Advanced Study in Mathematics, Harbin Institute of Technology, Harbin, 150001, China}
\email{\href{mailto:xxurann@stu.hit.edu.cn}{\textcolor{blue}{xxurann@stu.hit.edu.cn}}}
\author[Y. Zhu]{Yunpeng Zhu}
\address[Yunpeng Zhu]{Institute for Advanced Study in Mathematics, Harbin Institute of Technology, Harbin, 150001, China}
\email{\href{mailto:24s012030@stu.hit.edu.cn}{\textcolor{blue}{24s012030@stu.hit.edu.cn}}}
\hypersetup{pdftitle={Cotype 2 for Hardy quotients of noncommutative L\textonesuperior-spaces},pdfauthor={Yi Gao, Jinghao Huang, Ran Xu, Yunpeng Zhu}}
\date{}

\begin{document}
\begin{abstract}
We prove that for every subdiagonal algebra in an arbitrary von Neumann algebra \(M\),
the associated Hardy quotient \(L^1(M)/H^1(M)\) has cotype \(2\). This answers questions posed by Randrianantoanina (1998)
and by Pisier and Xu (2003).
\end{abstract}
\maketitle

\section{Introduction}

On the unit circle \(\T\) with normalized arc length \(m\), the norm of
a coset in \(L^1(\T)/H^1(\T)\) measures how closely its representative can
be approximated by analytic polynomials in \(L^1(\T)\). Cotype \(2\)
asks whether the sizes of several cosets can be estimated from the average
size of their signed sums. Bourgain proved this estimate and showed
that the quotient is a GT-space, meaning that every bounded operator
from it to a Hilbert space is absolutely \(1\)-summing \cite{Bourgain,Pisier}.
Lancien extended the cotype conclusion to weak-star Dirichlet algebras
\cite{Lancien}. Whether cotype \(2\) persists for triangular matrices
and for operator-valued analytic functions was already being asked
around the time of Bourgain's theorem \cite[p.~1500]{PX}.

In both questions below, \(M\) is a von Neumann algebra with a faithful normal
finite trace \(\tau\), normalized by \(\tau(1)=1\). The algebra may be
infinite dimensional. The Hardy space in each question is the closure
of the analytic algebra in the norm
\(\|f\|_{L^1(M,\tau)}=\tau((f^*f)^{1/2})\).

Randrianantoanina takes \(H^\infty\subseteq M\) to be a finite maximal
subdiagonal algebra.
Its diagonal is \(D=H^\infty\cap(H^\infty)^*\), and the conditional
expectation onto \(D\) preserves \(\tau\) \cite[Definition~2, p.~390]{Rand}.

\begin{problem}[Randrianantoanina (1998), {\cite[Problem~2, p.~402]{Rand}}]
\leavevmode\phantomsection\label{prob:rand}%
Does \(L^1(M,\tau)/H^1(M,\tau)\) have cotype \(2\), or at least finite cotype?
\end{problem}

Pisier and Xu write \(H^\infty(M)\) for a finite subdiagonal algebra
in \(M\) relative to the trace-preserving diagonal expectation, and
\(H^1(M)\) for its trace-norm closure \cite[\S8, pp.~1495--1496]{PX}.

\begin{problem}[Pisier and Xu (2003), {\cite[Problem~8.6, p.~1499]{PX}}]
\leavevmode\phantomsection\label{prob:px}%
Does \(L^1(M)/H^1(M)\) have cotype \(2\), or at least finite cotype?
\end{problem}

In both formulations the analytic algebra \(A\) is weak-star closed,
\(A+A^*\) is weak-star dense in \(M\), and the expectation onto
\(D=A\cap A^*\) satisfies \(E(ab)=E(a)E(b)\) for \(a,b\in A\).
For instance, the diagonal of a product of two upper triangular matrices
is the product of their diagonals. Maximality means that \(A\) admits
no larger subdiagonal algebra for the same expectation. In finite trace,
Exel's theorem gives this maximality from the stated conditions \cite{Exel}.

For general \(M\) we use Haagerup \(L^1(M)\), canonically the space
\(M_*\) of normal linear functionals on \(M\) \cite[\S3]{PX}.
For a faithful normal semifinite weight \(\nu\), the left ideal
\(\mathfrak n_\nu=\{a\in M:\nu(a^*a)<\infty\}\) consists of the elements
of \(M\) that are square-integrable with respect to \(\nu\).
For \(a\in\mathfrak n_\nu\), let \(j_\nu(a)\) denote its canonical vector in
\(L^2(M)\). Its norm satisfies
\(\|j_\nu(a)\|_{L^2(M)}^2=\nu(a^*a)\) \cite[Remark~2.1]{LX}.
For a unital algebra \(A\subseteq M\), its Hardy space is
\begin{equation}\label{eq:product}
 H^1_\nu(A)=\olsp^{\,L^1(M)}
 \{j_\nu(a)^*j_\nu(b):a\in A^*\cap\mathfrak n_\nu,\;
                        b\in A\cap\mathfrak n_\nu\}.
\end{equation}
For maximal subdiagonal algebras and weights preserved by the diagonal
expectation, this is the Haagerup Hardy space of
\cite[Definition~7.1]{LX}.

The following is our main theorem. It allows \(B+B^*\) to be weak-star
dense in \(N\) while the quotient is taken in \(M_*\).

\begin{theorem}\label{thm:main}
Let \(D\subseteq N\subseteq M\) be von Neumann algebras with the same
unit, and let \(F:M\to N\) and \(G:N\to D\) be faithful normal
conditional expectations. Let \(B\) be an algebra with
\(D\subseteq B\subseteq N\). Assume that
\[
 \overline{B+B^*}^{\,w^*}=N
 \qquad\text{and}\qquad
 G(b_1b_2)=G(b_1)G(b_2)\quad\text{for all }b_1,b_2\in B .
\]
Choose any faithful normal semifinite weight \(\psi\) on \(D\), and
put \(\nu=\psi\circ G\circ F\), \(H=H^1_\nu(B)\), and \(X=M_*/H\).
There is a numerical constant \(C\) such that for every integer
\(n\ge1\) and every \(x_1,\ldots,x_n\in X\),
\begin{equation}\label{eq:main}
 \left(\sum_{j=1}^n\|x_j\|_X^2\right)^{1/2}
 \le C\,\E_{\varepsilon}
       \left\|\sum_{j=1}^n\varepsilon_jx_j\right\|_X .
\end{equation}
Here \(\varepsilon_1,\ldots,\varepsilon_n\) are independent random signs,
each taking the values \(\pm1\) with equal probability. The constant is
independent of the algebras, expectations and weight.
\end{theorem}

For a coset \(x=f+H\), the norm in \eqref{eq:main} is the distance
\(\|x\|_X=\inf_{h\in H}\|f-h\|_{M_*}\). Thus the average size of a
randomly signed sum controls the sizes of its individual terms.
We write \(c_2(X)\) for the least constant in \eqref{eq:main}.
The Kahane--Khintchine inequalities identify this first-moment version
with the usual definition of cotype \(2\) \cite[\S6, p.~1485]{PX}.

\begin{corollary}\label{cor:PX}
Let \(D\subseteq A\subseteq M\), where \(M\) is a von Neumann algebra,
\(D\) is a unital von Neumann subalgebra and \(A\) is an algebra. Suppose that \(A+A^*\) is weak-star
dense in \(M\) and that a faithful normal conditional expectation
\(E:M\to D\) satisfies \(E(ab)=E(a)E(b)\) for \(a,b\in A\).
For every faithful normal semifinite weight \(\psi\) on \(D\),
\(L^1(M)/H^1_{\psi\circ E}(A)\) has cotype \(2\) with the constant of
Theorem~\ref{thm:main}. In particular,
\begin{enumerate}
\item In the setting of \hyperref[prob:rand]{Randrianantoanina (1998)}
\cite[Problem~2, p.~402]{Rand}, take \(A=H^\infty\) finite maximal subdiagonal.
Then \(L^1(M,\tau)/H^1(M,\tau)\) has cotype \(2\).
\item In the setting of \hyperref[prob:px]{Pisier and Xu (2003)}
\cite[Problem~8.6, p.~1499]{PX}, take \(A=H^\infty(M)\) finite subdiagonal.
Then \(L^1(M)/H^1(M)\) has cotype \(2\).
\end{enumerate}
\end{corollary}

\begin{proof}
Set \(N=M\), \(F=\id_M\), \(G=E\) and \(B=A\) in Theorem~\ref{thm:main}.
For the two tracial assertions choose
\(\psi=\tau|_D\). Since \(E\) preserves \(\tau\), the lifted weight is
\(\psi\circ E=\tau\). In the tracial realization the products in
\eqref{eq:product} are \(a^*b\) with \(a\in A^*\), \(b\in A\).
They all belong to \(A\), and taking \(a=1\) gives every \(b\in A\).
Their trace-norm closure is therefore precisely the denominator in
the corresponding question. The estimate \eqref{eq:main} on that
quotient gives cotype \(2\), hence also finite cotype.
\end{proof}

The proof of Theorem~\ref{thm:main}
occupies Section~\ref{sec:main-proof}. Its finite tracial estimate also
gives uniform bounds for the triangular matrix and trace-class-valued
Hardy quotients (Corollary~\ref{cor:trace-applications}).

The density assumption matters even in finite trace. Without it, the
quotient can have any prescribed least cotype \(2<q<\infty\)
(Example~\ref{ex:exact}). Requiring \(A\) to generate \(M\) still
allows quotients with no finite cotype (Example~\ref{ex:generation}).
A separate finite subdiagonal example shows that the GT conclusion of
Bourgain's theorem can fail for noncommutative Hardy quotients
(Example~\ref{ex:GT}).

\section{Proof of Theorem~\ref*{thm:main}}\label{sec:main-proof}

Subsections~\ref{sec:analytic}--\ref{sec:signs} prove cotype \(2\) in
finite trace. Subsection~\ref{sec:reduction} passes the estimate to
maximal subdiagonal algebras. Subsection~\ref{sec:envelope} identifies
the Hardy space of \(B\) in \(M_*\) and completes the proof.

\subsection{Analytic decompositions in finite trace}\label{sec:analytic}

Let \(M\) have a faithful normal tracial state \(\tau\), and let \(A\)
be finite subdiagonal with diagonal \(D\) and trace-preserving expectation
\(E:M\to D\). We write \(H^p(A)=[A]_{L^p(M,\tau)}\) for \(p=1,2\),
where brackets denote norm closure. We write \(L^p(M)\) for \(L^p(M,\tau)\)
in this and the next subsection. A von Neumann algebra as a norm
subscript denotes the operator norm. We need one family of representatives
that controls both norms in \eqref{eq:common-lift}.

For \(y=(y_j)_{j=1}^k\in L^1(M)^k\), put
\begin{align*}
 \Dnorm(y)&=\sum_j\|y_j\|_{L^1(M)},&
 \Cnorm(y)&=\left\|\left(\sum_j y_j^*y_j\right)^{1/2}\right\|_{L^1(M)},\\
 \Rnorm(y)&=\left\|\left(\sum_j y_jy_j^*\right)^{1/2}\right\|_{L^1(M)},&
 \Snorm(y)&=\inf_{y=c+r}\bigl(\Cnorm(c)+\Rnorm(r)\bigr).
\end{align*}
The column and row norms \(\Cnorm,\Rnorm\) are the trace norms of the
corresponding rectangular matrices, using counting trace on the matrix
index \cite[\S6, pp.~1485--1486]{PX}. These four norms are
equivalent for fixed \(k\). In particular, \(H^1(A)^k\) is
closed for each one. For \(t>0\), set
\begin{equation}\label{eq:k-functional}
 K(t,y)=\inf_{y=d+c+r}
   \bigl(\Dnorm(d)+t\Cnorm(c)+t\Rnorm(r)\bigr).
\end{equation}

\begin{lemma}\label{lem:analytic}
If \(f\in H^1(A)^k\), \(t>0\), and \(\delta>0\), there exist
\(d,c,r\in H^1(A)^k\) with \(f=d+c+r\) and
\begin{equation}\label{eq:analytic-bound}
 \Dnorm(d)+t\Cnorm(c)+t\Rnorm(r)
 \leq \kappa K(t,f)+\delta,\qquad \kappa=1+2\sqrt{2}.
\end{equation}
\end{lemma}

\begin{proof}
We factor a single analytic element whose coefficients recover \(f\).

First suppose \(t\geq1\), and put \(m=\lfloor t^2\rfloor\).
For each \(j\leq k\), let \(G_j\) be a copy of
\(\mathbb Z_2\times\mathbb Z_m\), where \(\mathbb Z_m\) is the cyclic
group of order \(m\). In their free product \(\Gamma=*_{j=1}^kG_j\), each nonidentity element
is uniquely written as a product of nonidentity letters from the groups
\(G_j\), with neighboring letters from different groups. We write
\(|g|\) for the number of letters in \(g\), and \(|1|=0\). Let \(N=L(\Gamma)\) be its group von Neumann algebra with
canonical trace \(\tr\). In \(L(G_j)=L^\infty(\widehat G_j)\),
where \(\widehat G_j\) is the finite group of characters of \(G_j\),
choose \(u_j\) to be the difference of the indicator functions of two
distinct atoms, and set \(v_j=mu_j\). The \(2m\) atoms have equal mass.
The \(u_j\) are centered and supported in different free factors in the
group Fourier expansion. Consequently
\begin{equation}\label{eq:coefficient-orthogonality}
 \|u_j\|_N=1,\quad \|u_j\|_{L^2(N)}^2=m^{-1},\quad \|v_j\|_{L^1(N)}=1,
 \quad \tr(u_i v_j)=\delta_{ij},\quad \tr(v_i^*v_j)=m\delta_{ij}.
\end{equation}
Define \(T(y)=\sum_j y_j\otimes v_j\) and
\(S_j(Z)=(\id\otimes\tr)((1\otimes u_j)Z)\). Each \(S_j\) is an
\(L^1\)-contraction, and \eqref{eq:coefficient-orthogonality} gives \(S_jT(y)=y_j\).
We have \(\|T(y)\|_{L^1(M\bar\otimes N)}\leq\Dnorm(y)\). To obtain the column estimate write
\(b=(\sum_j y_j^*y_j)^{1/2}\). The polar decomposition of the column
gives \(y_j=a_jb\), where \(\sum_j a_j^*a_j\leq1\). Thus
\[
 T(y)=\left(\sum_j a_j b^{1/2}\otimes v_j\right)(b^{1/2}\otimes1).
\]
In the product trace \(\tau\otimes\tr\), all mixed terms in the square
of the first factor's \(L^2\)-norm vanish because
\(\tr(v_i^*v_j)=m\delta_{ij}\). The remaining sum is
\(m\,\tau(b^{1/2}(\sum_j a_j^*a_j)b^{1/2})\le m\tau(b)\).
The second factor has squared \(L^2\)-norm \(\tau(b)\).
Noncommutative H\"older \cite[\S1]{PX} gives
\(\|T(y)\|_{L^1(M\bar\otimes N)}\leq\sqrt m\,\Cnorm(y)\). Taking adjoints gives the row
estimate. Taking the infimum in \eqref{eq:k-functional} yields
\begin{equation}\label{eq:synthesis}
 \|T(f)\|_{L^1(M\bar\otimes N)}\leq K(t,f).
\end{equation}

Let \(B\) be the weak-star closure of the algebraic tensor product
\(A\odot N\) in the spatial von Neumann tensor product \(M\bar\otimes N\).
Then \(B\) is finite subdiagonal for
\(\Psi=E\otimes\id\). Indeed, separate weak-star continuity extends
multiplicativity of \(\Psi\) on \(A\odot N\) to \(B\), and \(B+B^*\)
contains the weak-star dense space \((A+A^*)\odot N\).
If \(x\in B\cap B^*\), multiplicativity gives
\(\Psi(x^*x)=\Psi(x)^*\Psi(x)\). Taking the trace gives
\(\|x-\Psi(x)\|_{L^2(M\bar\otimes N)}=0\). The diagonal is therefore \(D\bar\otimes N\).

As \(f\in H^1(A)^k\), we have \(T(f)\in H^1(B)\). By Riesz
factorization \cite[Theorem~3.4]{BX}, for any \(\eta>0\) there exist
\(G,H\in H^2(B)\) such that
\begin{equation}\label{eq:riesz-factors}
 T(f)=GH,\qquad \|G\|_{L^2(M\bar\otimes N)}\|H\|_{L^2(M\bar\otimes N)}\leq\|T(f)\|_{L^1(M\bar\otimes N)}+\eta .
\end{equation}
The \(L^2\)-closure of \(A\odot N\) equals \(H^2(B)\), since every
\(L^2\)-functional on the finite algebra is normal. Hence in the group
Fourier expansions \(G=\sum_g G_g\otimes\lambda_g\) and
\(H=\sum_h H_h\otimes\lambda_h\), all coefficients belong to \(H^2(A)\).
Here \(\lambda_g\) denotes the left regular representation of \(\Gamma\).
By Parseval, the sums of \(\|G_g\|_{L^2(M)}^2\) and \(\|H_h\|_{L^2(M)}^2\) equal
\(\|G\|_{L^2(M\bar\otimes N)}^2\) and \(\|H\|_{L^2(M\bar\otimes N)}^2\), respectively. Write \(\gamma_j(w)=\tr(u_j\lambda_w)\). Its support is
contained in \(G_j\setminus\{1\}\), and
\(\sum_w|\gamma_j(w)|^2=1/m\). We split the expression
\begin{equation}\label{eq:product-coefficients}
 S_j(GH)=\sum_{g,h}\gamma_j(gh)G_gH_h
\end{equation}
according as \(|g|>|h|\), \(|h|>|g|\), or \(|g|=|h|\).
We first work with finite Fourier sums.

\emph{The terms with \(|g|>|h|\).}
Write \(a=gh\in G_j\setminus\{1\}\). Since \(g=ah^{-1}\) is longer
than \(h\), its first letter is \(a\) and its remaining letters form
\(h^{-1}\). If \(h\) ended in \(G_j\), multiplying its inverse by \(a\)
on the left would give at most \(|h|\) letters. For each \(h\) that is empty or
ends outside \(G_j\), put \(P_{jh}=\sum_{a\in G_j\setminus\{1\}}
\gamma_j(a)G_{ah^{-1}}\), and set \(P_{jh}=0\) otherwise. Reading the first letter of \(g\) recovers \(j,a\), and the rest
recovers \(h\). Each coefficient \(G_g\) therefore occurs at most once.
Cauchy--Schwarz gives
\[
 \sum_{j,h}\|P_{jh}\|_{L^2(M)}^2\leq m^{-1}\|G\|_{L^2(M\bar\otimes N)}^2.
\]
The contribution \(c_j=\sum_h P_{jh}H_h\) is the \(j\)-th entry of the
column obtained by multiplying the matrix \((P_{jh})\) by the column
\((H_h)\). Rectangular H\"older therefore gives
\begin{equation}\label{eq:column-part}
 \Cnorm(c)\leq m^{-1/2}\|G\|_{L^2(M\bar\otimes N)}\|H\|_{L^2(M\bar\otimes N)} .
\end{equation}

\emph{The terms with \(|h|>|g|\).}
Write \(b=gh\in G_j\setminus\{1\}\). Since \(|h|>|g|\), appending
\(b\) to \(g^{-1}\) adds one letter. Thus the last letter of \(h\) is \(b\). For \(g\) empty or beginning outside \(G_j\), put
\(Q_{gj}=\sum_{b\in G_j\setminus\{1\}}\gamma_j(b)H_{g^{-1}b}\).
Set the other entries equal to zero. The last letter determines \(j,b\), and the remaining letters determine
\(g\). Hence
\(\sum_{g,j}\|Q_{gj}\|_{L^2(M)}^2\leq m^{-1}\|H\|_{L^2(M\bar\otimes N)}^2\).
Multiplying the row \((G_g)\) by \((Q_{gj})\) yields a row \(r\)
with
\begin{equation}\label{eq:row-part}
 \Rnorm(r)\leq m^{-1/2}\|G\|_{L^2(M\bar\otimes N)}\|H\|_{L^2(M\bar\otimes N)} .
\end{equation}

\emph{The terms with \(|g|=|h|\).}
If \(gh\in G_j\setminus\{1\}\), cancellation leaves unique expressions
\(g=aw\) and \(h=w^{-1}b\), where \(a,b\in G_j\setminus\{1\}\) and
\(w\) is empty or begins outside \(G_j\). We may include \(ab=1\)
since \(\gamma_j(1)=0\). The scalar matrix
\((\gamma_j(ab))_{a,b\in G_j\setminus\{1\}}\) is a contraction on
\(\ell^2\). Indeed its bilinear form on \(\alpha,\beta\) is
\(\tr(u_jUV)\), where \(U=\sum_a\alpha_a\lambda_a\) and
\(V=\sum_b\beta_b\lambda_b\). Its absolute value is at most
\(\|\alpha\|_{\ell^2(G_j\setminus\{1\})}\|\beta\|_{\ell^2(G_j\setminus\{1\})}\). Let \(K_j\) be the direct sum of this
matrix over the admissible words \(w\). Let \(P_j\) be the row with
entries \(G_{aw}\), indexed by \((w,a)\), and \(Q_j\) the column with
entries \(H_{w^{-1}b}\), indexed by \((w,b)\). The equal-length
contribution is \(d_j=P_jK_jQ_j\). Each nonempty word has a unique
first and last letter. Summing first over the words and then over
the free factors gives
\begin{equation}\label{eq:diagonal-part}
 \Dnorm(d)\le
 \left(\sum_{j,w,a}\|G_{aw}\|_{L^2(M)}^2\right)^{1/2}
 \left(\sum_{j,w,b}\|H_{w^{-1}b}\|_{L^2(M)}^2\right)^{1/2}
 \le \|G\|_{L^2(M\bar\otimes N)}\|H\|_{L^2(M\bar\otimes N)} .
\end{equation}
The three cases of \eqref{eq:product-coefficients} give bounded bilinear
maps. They extend continuously
from finite Fourier sums. Their values have coordinates in \(H^1(A)\)
because products of bounded analytic approximants belong to \(A\), and
H\"older gives convergence of their products in \(L^1(M)\).
As \(L^2\)-convergence of both factors implies \(L^1\)-convergence of
their products, \(d_j+c_j+r_j=S_j(GH)=S_jT(f)=f_j\).
Adding \eqref{eq:diagonal-part} to \(t\) times
\eqref{eq:column-part} and \eqref{eq:row-part}, then applying
\eqref{eq:riesz-factors} and \eqref{eq:synthesis}, gives
\[
 \Dnorm(d)+t\Cnorm(c)+t\Rnorm(r)
 \le (1+2t/\sqrt m)\|G\|_{L^2(M\bar\otimes N)}\|H\|_{L^2(M\bar\otimes N)}
 \le (1+2\sqrt2)\bigl(K(t,f)+\eta\bigr).
\]
Here \(m=\lfloor t^2\rfloor\) gives \(t/\sqrt m\le\sqrt2\). Choose
\(\eta\) so that the final error is at most \(\delta\).

For \(0<t<1\), the inequality \(\Snorm\leq\Dnorm\) implies
\(K(t,f)=t\Snorm(f)\). At \(t=1\) the construction uses \(m=1\) and
has total cost at most \(3(\Snorm(f)+\eta)\). Add \(d\) to the
column part, using \(\Cnorm(d)\leq\Dnorm(d)\), and multiply the last
bound by \(t\). This proves the lemma at the remaining scales.
\end{proof}

\subsection{Cotype in the finite tracial quotient}
\label{sec:signs}
Let \(X=L^1(M,\tau)/H^1(A)\) in the setting of Subsection~\ref{sec:analytic}.
If \(I\) is a finite set of cardinality \(N_0\) with the uniform probability
measure, use the normalized tuple norms
\begin{equation}\label{eq:cube-norms}
 P_0(f)=N_0^{-1}\Dnorm(f),\qquad P_1(f)=N_0^{-1/2}\Snorm(f).
\end{equation}
For \(i=0,1\), let \(Q_i(v)\) be the infimum of \(P_i(f)\) over all
tuples \(f=(f_s)_{s\in I}\) with \(f_s+H^1(A)=v_s\) for each \(s\).
In particular \(Q_0(v)=\E_{s\in I}\|v_s\|_X\).

\begin{lemma}\label{lem:lifting}
Put \(K_0=1+2\kappa\). For any \(v\in X^I\) and \(\eta>0\) there is
a representative \(f\in L^1(M)^I\) of \(v\) satisfying simultaneously
\begin{equation}\label{eq:common-lift}
 P_0(f)\leq K_0 Q_0(v)+\eta,\qquad
 P_1(f)\leq K_0 Q_1(v)+\eta .
\end{equation}
\end{lemma}

\begin{proof}
Write \(a=Q_0(v)\), \(b=Q_1(v)\). If \(v=0\) take \(f=0\).
Otherwise \(a,b>0\), since the analytic tuples form a closed subspace
for both norms. Set \(t=a/b\). Choose representatives \(y,z\) of
\(v\) with \(P_0(y)\) and \(P_1(z)\) arbitrarily close to \(a\) and \(b\),
respectively. Then \(h=y-z\) is analytic and its ambient
\(K\)-functional for \((P_0,P_1)\) at \(t\) is at most \(P_0(y)+tP_1(z)\).
By \eqref{eq:k-functional} and \eqref{eq:cube-norms}, the normalized
\(K\)-functional is \(N_0^{-1}K(t\sqrt{N_0},h)\). We can therefore
apply \eqref{eq:analytic-bound} at the scale \(t\sqrt{N_0}\). Combining the
analytic row and column terms gives \(h=h_0+h_1\) with both tuples
analytic and \(P_0(h_0)+tP_1(h_1)\leq 2\kappa a+\delta\), for
arbitrarily small \(\delta>0\). Now \(f=y-h_0=z+h_1\) is a common
representative. Indeed,
\[
 P_0(f)\le P_0(y)+P_0(h_0),\qquad P_1(f)\le P_1(z)+P_1(h_1).
\]
The bound on the decomposition gives \(P_0(h_0)\le 2\kappa a+\delta\)
and \(P_1(h_1)\le 2\kappa b+\delta/t\), since \(a/t=b\).
Choosing the initial approximation errors and \(\delta\) small enough
proves both estimates for this same \(f\).
\end{proof}

On the sign cube \(I=\{-1,1\}^n\), let \(s_j\) be the \(j\)-th
coordinate and let \(\E_s\) denote uniform expectation.

\begin{lemma}\label{lem:walsh}
If \(f\in L^1(M)^I\) and \(z_j=\E_s s_j f_s\), then
\begin{equation}\label{eq:walsh-bound}
 \Snorm(z)\leq 2\,3^{1/4} \bigl(P_0(f)P_1(f)\bigr)^{1/2}.
\end{equation}
\end{lemma}

\begin{proof}
By row and column trace duality, \(\Snorm(z)\) is the supremum of
\(\left|\sum_j\tau(z_j b_j)\right|\) over tuples \(b_j\in M\) with
\(\sum_j b_j^*b_j\leq1\) and \(\sum_j b_jb_j^*\leq1\).
For the averaged trace pairing on \(I\), the dual of \(P_0\) is the
supremum norm, and the dual norm of \(P_1\) is
\begin{equation}\label{eq:dual-cube}
 P_1^*(b)=\max\left\{
  \|\E_s b_s^*b_s\|_M^{1/2},
  \|\E_s b_sb_s^*\|_M^{1/2}\right\}.
\end{equation}
These formulas follow by writing tuples as rectangular matrices and
taking the dual of the row-plus-column norm.

Fix an admissible test tuple and put \(B_s=\sum_j s_j b_j\). We claim
\begin{equation}\label{eq:fourth}
 \E_s (B_sB_s^*)^2\leq3\,1,\qquad \E_s (B_s^*B_s)^2\leq3\,1.
\end{equation}
In the expansion of the fourth moment the expectation of a term is
zero if any sign occurs an odd number of times. The surviving indices
therefore come in pairs. For the first estimate, sum over the three
ways of pairing the four positions. The all-equal term is positive and
must be subtracted twice. Two pairings give
\((\sum_i b_i b_i^*)^2\) and
\(\sum_i b_i(\sum_j b_j^*b_j)b_i^*\), each bounded by \(1\).
For the crossing pairing put \(c_{ij}=b_i b_j^*\). The sum
\(\sum_{ij}c_{ij}c_{ij}\) is self-adjoint and has norm bounded by
\[
 \left\|\sum_{ij}c_{ij}c_{ij}^*\right\|_M^{1/2}
 \left\|\sum_{ij}c_{ij}^*c_{ij}\right\|_M^{1/2}\leq1 .
\]
This gives the first estimate. Applying it to \((b_j^*)_j\) gives
the second.

For \(L>0\) use the polar decomposition \(B_s=U_s|B_s|\) and set
\(G_s=U_s\min(|B_s|,L)\) and \(H_s=B_s-G_s\). This cuts off the singular values at \(L\).
Then \(\sup_s\|G_s\|_M\leq L\) and
\(H_s^*H_s\leq L^{-2}(B_s^*B_s)^2\).
Conjugating by \(U_s\) gives \(H_sH_s^*\leq L^{-2}(B_sB_s^*)^2\).
Substituting \eqref{eq:fourth} into \eqref{eq:dual-cube} gives
\(P_1^*(H)\leq\sqrt3/L\). Therefore
\[
 \left|\sum_j\tau(z_j b_j)\right|
 =\left|\E_s\tau(f_s B_s)\right|
 \leq L P_0(f)+\frac{\sqrt3}{L}P_1(f).
\]
Taking the supremum over test tuples and minimizing in \(L>0\) gives
\eqref{eq:walsh-bound}.
\end{proof}

\begin{proposition}\label{prop:finite}
Inequality \eqref{eq:main} holds for every finite tracial subdiagonal
algebra with \(C=4\sqrt3\,(3+4\sqrt2)^2\).
\end{proposition}

\begin{proof}
Fix \(x_1,\ldots,x_n\in X\) and set
\[
 v_s=\sum_j s_jx_j,\qquad R=\E_s\|v_s\|_X,\qquad
 P=\inf\{\Snorm(g):[g_j]=x_j\ (1\leq j\leq n)\}.
\]
Our goal is to bound \(P\) by a multiple of \(R\), then show that
\(P\) dominates the left side of \eqref{eq:main}.
Here \(\Snorm\) on the coefficient index uses counting measure, whereas
\(P_0,P_1\) on the cube use probability measure. Thus \(Q_0(v)=R\).
Also \(Q_1(v)\leq P\). Indeed, if \(g_j=c_j+r_j\) represents \(x_j\),
then \(s\mapsto\sum_j s_jg_j\) represents \(v\). The map
\((c_j)\mapsto(\sum_j s_jc_j)_s\) preserves the column norm with these
normalizations, by \(\E_s(s_i s_j)=\delta_{ij}\). It also preserves the
row norm. The claim follows by infimizing over decompositions and
representatives.

The simultaneous bounds \eqref{eq:common-lift} give representatives \(f_s\) of \(v_s\) with
\(P_0(f)\leq K_0 R+\eta\) and \(P_1(f)\leq K_0 P+\eta\). Since
the quotient map is linear, the coset of \(z_j=\E_s s_j f_s\) is
\(\E_s s_jv_s=\sum_i(\E_s s_j s_i)x_i=x_j\). Thus \(P\le\Snorm(z)\).
Substituting these bounds into \eqref{eq:walsh-bound} and letting
\(\eta\downarrow0\) yields
\begin{equation}\label{eq:quotient-lift}
 P\leq 2\,3^{1/4}K_0(RP)^{1/2},\qquad
 P\leq 4\sqrt3\,K_0^2 R .
\end{equation}
For \(P>0\) the second bound follows by dividing the first by
\(\sqrt P\) and squaring. For \(P=0\) it holds directly.

For each \(j\) choose a norming functional \(a_j\in X^*\) with
\(\|a_j\|_{X^*}\leq1\) and \(a_j(x_j)=\|x_j\|_X\). Under the trace pairing,
\(X^*\) is the annihilator of \(H^1(A)\) in \(M\). For \(\lambda_j\geq0\)
with \(\sum_j\lambda_j^2\leq1\), the tuple \(b_j=\lambda_j a_j\)
meets both dual constraints, since \(a_j^*a_j,a_ja_j^*\le1\) as
operators in \(M\). For every family of lifts \(g_j\) this gives
\[
 \sum_j\lambda_j\|x_j\|_X
 =\sum_j\tau(g_j b_j)\le \Snorm(g).
\]
Taking the infimum over \(g\) bounds the sum by \(P\). The supremum
over \(\lambda\) is \((\sum_j\|x_j\|_X^2)^{1/2}\) by Euclidean duality.
Combining this with \eqref{eq:quotient-lift} proves the proposition, since
\(K_0=1+2\kappa=3+4\sqrt2\).
\end{proof}

\subsection{Passage to Haagerup Hardy spaces}
\label{sec:reduction}
We pass through finite corners and then use Haagerup reduction.
At each step the embedding must preserve distance to the Hardy space.

Let \(D=A\cap A^*\) and let \(E:M\to D\) be the diagonal expectation. For a faithful normal semifinite weight \(\varphi\) on \(D\),
put \(\nu=\varphi\circ E\). Then
\(\mathfrak n_\nu\) is a left ideal of \(M\) containing
\(\mathfrak n_\varphi\). Since the latter is weak-star dense in \(D\),
the weak-star closure of \(\mathfrak n_\nu\) is a left ideal containing
\(1\), and hence is all of \(M\). This proves semifiniteness of \(\nu\).
Faithfulness and normality follow from those of \(E\) and \(\varphi\).
In particular \(\nu\circ E=\nu\) and \(\nu|_D=\varphi\).

\begin{lemma}\label{lem:retract}
Let \(J:F\to Z\) be a linear isometry with a contractive left inverse
\(W:Z\to F\).
If \(U\subseteq F\) and \(V\subseteq Z\) are closed linear
subspaces with \(JU\subseteq V\) and \(WV\subseteq U\), then \(J\) induces
an isometry \(F/U\to Z/V\).
\end{lemma}

\begin{proof}
The inclusion \(JU\subseteq V\) gives \(\dist_Z(Jf,V)\leq\dist_F(f,U)\).
For \(v\in V\), we have
\(\dist_F(f,U)\leq\|f-Wv\|_F\leq\|Jf-v\|_Z\). Infimizing over \(v\) gives
the reverse bound.
\end{proof}

\begin{proposition}\label{prop:maximal}
Let \(A\) be maximal subdiagonal in an arbitrary von Neumann algebra
\(M\), with diagonal expectation \(E\). For each lifted weight
\(\nu=\varphi\circ E\), the quotient \(L^1(M)/H^1_\nu(A)\) satisfies
\eqref{eq:main} with the constant of Proposition~\ref{prop:finite}.
\end{proposition}

\begin{proof}
First let \(\tau\) be a faithful normal semifinite trace preserved by
\(E\), with \(\tau|_D\) semifinite. In the tracial realization,
\(H^1(A,\tau)\) is the \(L^1\)-closure of \(A\cap L^1(M,\tau)\)
\cite[\S9, Proposition~9.1]{LX}. Choose an increasing net
\(e_\alpha\uparrow1\) of nonzero projections in \(D\) of finite trace.
For \(e=e_\alpha\), the algebra \(eAe\)
is finite subdiagonal in \(eMe\) and
\[
 H^1(eAe,\tau|_{eMe})=eH^1(A,\tau)e .
\]
Indeed, compression carries the analytic core into \(eAe\), and
\(eAe\) itself lies in the ambient core. Compression on \(L^1\) and
extension by zero are contractions, so Lemma~\ref{lem:retract} embeds
the corner quotient isometrically into the original quotient. For each
\(f\in L^1(M,\tau)\), factoring \(f\) as a product of two \(L^2\)
elements and using strong convergence of left and right multiplication by
\(e_\alpha\) on \(L^2\) gives \(\|f-e_\alpha f e_\alpha\|_{L^1(M,\tau)}\to0\).
Thus a common corner approximates
any prescribed finite family of cosets. Normalizing the trace on the
corner scales both sides of \eqref{eq:main} equally. Apply
Proposition~\ref{prop:finite} in that corner and pass to the limit,
which involves only finitely many sign sums. This proves the semifinite
tracial estimate with the same \(C\).

For \(\nu=\varphi\circ E\), use the crossed product
\(\mathcal R=M\rtimes_{\sigma^\nu}\mathbb Z[1/2]\) from the Haagerup
reduction, where \(\sigma^\nu\) is the modular action. Let \(\widehat A\)
be the weak-star closed algebra generated by \(A\) and the implementing
unitaries. Put \(Z=L^1(\mathcal R)\), \(V=H^1(\widehat A)\).
Labuschagne and Xu supply semifinite tracial algebras
\((\mathcal R_n,\tau_n)\), maximal subdiagonal algebras
\(A_n\subseteq\mathcal R_n\), and isometries
\(J_n:L^1(\mathcal R_n,\tau_n)\to Z\)
\cite[Theorem~4.12 and Proposition~9.2(1)--(3)]{LX}.
Their ranges increase to a dense subspace of \(Z\).
Moreover, \(J_n H^1(A_n,\tau_n)\subseteq V\), and the contractive
projection onto the range of \(J_n\) maps \(V\) onto
\(J_n H^1(A_n,\tau_n)\). The diagonal expectations on \(\mathcal R_n\)
preserve \(\tau_n\), whose restrictions to the diagonals are semifinite.
Lemma~\ref{lem:retract} now embeds each tracial quotient isometrically
into \(Z/V\). Their images increase and have dense union there. For any
finite family in \(Z/V\), approximate its entries in a common image and
apply the semifinite tracial estimate. Continuity of both sides of
\eqref{eq:main} gives the same estimate on \(Z/V\).

Finally the inclusion of \(M\) in \(\mathcal R\) induces an isometry
\(J:L^1(M)\to Z\). It sends each product in \eqref{eq:product} into
\(V\), since the inclusion respects \(L^2\) products and
the image of \(A\) lies in \(\widehat A\). The expectation onto \(M\) is a
contractive left inverse and maps \(V\) onto \(H^1(A)\)
\cite[Proposition~9.2(3)]{LX}. By Lemma~\ref{lem:retract},
\[
 \|f+H^1(A)\|_{L^1(M)/H^1(A)}
   =\|Jf+V\|_{Z/V}\qquad(f\in L^1(M)).
\]
The same identity holds for each signed sum, by linearity of \(J\).
The cotype estimate on \(Z/V\) therefore gives the desired estimate.
\end{proof}

\subsection{The maximal envelope and the ambient quotient}
\label{sec:envelope}
We first identify the Hardy space of the original algebra with that of
its maximal extension. We then pass from \(N_*\) to \(M_*\).

For a linear subspace \(S\) of a von Neumann algebra \(P\), write
\(S_{\perp,P}=\{\omega\in P_*:\omega(s)=0\text{ for all }s\in S\}\),
omitting \(P\) when it is clear. For
\(U\subseteq P_*\) we write \(U^\perp=\{x\in P:\omega(x)=0\text{ for all }\omega\in U\}\).

\begin{proposition}\label{prop:dense}
Let \(D\subseteq A\subseteq M\) with \(M,D\) von Neumann algebras having
the same unit. Suppose \(A+A^*\) is weak-star dense in \(M\) and a faithful
normal conditional expectation \(E:M\to D\) is multiplicative on the
algebra \(A\). For the maximal subdiagonal envelope \(B\) in \(M\),
\(B_0=\{b\in B:E(b)=0\}\), and each lifted weight \(\nu=\psi\circ E\)
with \(\psi\) faithful, normal and semifinite on \(D\), we have
\[
 H^1_\nu(A)=H^1_\nu(\overline A^{\,w^*})=H^1_\nu(B)=(B_0)_{\perp,M}.
\]
The quotient satisfies \eqref{eq:main} with
\(K_{\mathrm{tr}}=4\sqrt3(3+4\sqrt2)^2\).
\end{proposition}

\begin{proof}
Put \(C=\overline A^{\,w^*}\). Separate weak-star continuity of
multiplication and normality of \(E\) imply, by taking closures in one
variable at a time, that \(C\) is an algebra and \(E\) is multiplicative
on \(C\). If \(x\in C\cap C^*\), then \(y=x-E(x)\) and \(y^*\) belong
to \(C\). Hence \(E(y^*y)=E(y)^*E(y)=0\), so faithfulness gives
\(x=E(x)\). Thus \(C\cap C^*=D\), and the assumed density makes \(C\)
subdiagonal in \(M\).
Let \(B\) be its maximal subdiagonal envelope for \(E\), supplied by
\cite[Theorem~6.5]{LX}, and put \(C_0=C\cap\ker E\).

\emph{Passage to the weak-star closure.}
Fix \(\psi\) and \(\nu=\psi\circ E\). For a linear space \(F\subseteq M\)
write \(K(F)=[j_\nu(F\cap\mathfrak n_\nu)]_{L^2(M)}\). The diagonal
approximants \(d_\lambda\in D\cap\mathfrak n_\nu\) from the proof of
\cite[Proposition~6.2]{LX} satisfy
\(j_\nu(y d_\lambda)\rightharpoonup j_\nu(y)\) weakly in \(L^2(M)\)
for every \(y\in\mathfrak n_\nu\). If \(y\in C\cap\mathfrak n_\nu\), take a net
\(a_i\in A\) converging weak-star to \(y\). For fixed \(\lambda\),
\[
 j_\nu(a_i d_\lambda)=a_i j_\nu(d_\lambda)
   \rightharpoonup yj_\nu(d_\lambda)=j_\nu(y d_\lambda)
\]
because the standard representation is normal. Each \(a_i d_\lambda\)
belongs to \(A\cap\mathfrak n_\nu\), as \(D\subseteq A\) and
\(\mathfrak n_\nu\) is a left ideal. The closed linear space \(K(A)\)
is weakly closed. Taking the two limits successively gives
\(K(C)=K(A)\). Applied to \(A^*\), the same argument gives
\(K(C^*)=K(A^*)\). By H\"older and \eqref{eq:product},
\(H^1_\nu(A)=H^1_\nu(C)\).

\emph{Passage to the envelope.}
Use the orthogonal decomposition
\begin{equation}\label{eq:l2-decomp}
 L^2(M)=K_1\oplus K_2\oplus K_3,\qquad
 K_1=K(C_0),\quad K_2=K(D),\quad K_3=K(C_0^*)
\end{equation}
of Labuschagne and Xu \cite[Lemma~6.4]{LX}. By \cite[Lemma~6.6]{LX}, \(K(B_0)=K_1\) and
\(K(B_0^*)=K_3\). For \(c\in C\cap\mathfrak n_\nu\), the Schwarz
inequality for \(E\) and invariance of \(\nu\) give
\(\nu(E(c)^*E(c))\leq\nu(c^*c)\). Decomposing \(c\) into \(E(c)\)
and \(c-E(c)\), and doing the same for \(C^*,B,B^*\), yields
\[
 K(C)=K(B)=U:=K_1\oplus K_2,\qquad
 K(C^*)=K(B^*)=V:=K_2\oplus K_3.
\]
Thus the two product closures agree once more. For the maximal algebra
\(B\), \cite[Theorem~7.3, \(q=2\)]{LX} gives \(V^*=U\). Consequently
\begin{equation}\label{eq:hardy-products}
 H^1_\nu(C)=H^1_\nu(B)=\olsp^{\,L^1(M)}\{uv:u,v\in U\}.
\end{equation}

\emph{Identification in the predual.}
Use the bilinear pairing \((x,f)\mapsto\operatorname{Tr}(xf)\)
between \(M\) and \(L^1(M)\), where \(\operatorname{Tr}\) is the
canonical Haagerup functional on \(L^1(M)\), and the inner product linear in its first
variable on \(L^2(M)\). Cyclicity of the Haagerup pairing gives
\(\operatorname{Tr}(xuv)=\langle xu,v^*\rangle\). By \eqref{eq:hardy-products}, \(x\) annihilates \(H^1_\nu(B)\) exactly
when \(\langle xu,v^*\rangle=0\) for every \(u,v\in U\). Since
\(U^*=V\), this means \(xU\subseteq V^\perp=K_1\) by \eqref{eq:l2-decomp}.
Every \(x\in B_0\) satisfies this inclusion by \cite[Lemma~6.6(2)]{LX}.
Conversely, \(xU\subseteq K_1\) gives \(xU\subseteq U\) and
\(x^*V\subseteq U^\perp=K_3\subseteq V\). The invariant subspace
description of the envelope in the proof of \cite[Theorem~6.5]{LX}
now gives \(x\in B\). On \(K_2=L^2(D)\), compression of \(x\) to
\(K_2\) acts by left multiplication by \(E(x)\). Indeed, for
\(d,e\in D\cap\mathfrak n_\nu\),
\[
 \langle xj_\nu(d),j_\nu(e)\rangle
  =\nu(e^*xd)=\psi(e^*E(x)d)
  =\langle E(x)j_\nu(d),j_\nu(e)\rangle .
\]
Since \(xK_2\subseteq K_1\), the compression vanishes. The action of
\(D\) on \(L^2(D)\) is faithful, so \(E(x)=0\). This proves
\((H^1_\nu(B))^\perp=B_0\). Taking preannihilators and using norm
closure gives \(H^1_\nu(A)=(B_0)_\perp\). Proposition~\ref{prop:maximal}
applied to \(B\) yields \eqref{eq:main} on this very quotient.
\end{proof}

\begin{lemma}\label{lem:predual}
For every von Neumann algebra \(P\), its predual and every closed
subspace of its predual satisfy the first-moment cotype \(2\) inequality
with the constant \(K_{\mathrm{tr}}\) of Proposition~\ref{prop:dense}.
\end{lemma}

\begin{proof}
Preduals have cotype \(2\) by \cite[Corollary~5.8]{PX}. To see that
the particular constant \(K_{\mathrm{tr}}\) suffices, take the upper triangular
algebra \(T\subseteq M_2(P)\) with its block diagonal expectation \(G\).
Here \(T+T^*=M_2(P)\). The algebra \(T\) is already maximal for \(G\).
Indeed, if \(y\) belongs to a multiplicative extension, then
\(G(e_{12}y)=G(e_{12})G(y)=0\), giving \(y_{21}=0\).
Thus \(T_0=\{e_{12}a:a\in P\}\), in matrix-unit notation. Restriction
\(\omega\mapsto(a\mapsto\omega(e_{12}a))\) maps \(M_2(P)_*\)
contractively onto \(P_*\) with kernel \((T_0)_{\perp,M_2(P)}\).
Its contractive right inverse sends \(\rho\) to \(y\mapsto\rho(y_{12})\).
The quotient is therefore isometric to \(P_*\). Apply
Proposition~\ref{prop:dense} to \(T\), and restrict the resulting
inequality to the given subspace.
\end{proof}

\begin{proposition}\label{prop:ambient}
Let \(D\subseteq A\subseteq N\subseteq M\) be unital inclusions, with
\(M,N,D\) von Neumann algebras and \(A\) an algebra. Suppose
\begin{enumerate}
\item[(i)] \(\overline{A+A^*}^{\,w^*}=N\).
\item[(ii)] There are faithful normal conditional expectations
\(F:M\to N\) and \(E:M\to D\) satisfying \(E\circ F=E\), with
\(E\) multiplicative on \(A\).
\end{enumerate}
Let \(B\) be the maximal subdiagonal envelope of \(\overline A^{\,w^*}\)
in \(N\) for \(E|_N\), and let \(B_0=B\cap\ker E\). For a faithful normal
semifinite weight \(\psi\) on \(D\), write \(H^1_M(A)=H^1_{\psi\circ E}(A)\).
Then
\begin{equation}\label{eq:ambient-denominator}
 H^1_M(A)=F_*\big((B_0)_{\perp,N}\big)
         =\big(F^{-1}(B_0)\big)_{\perp,M},
 \qquad F_*\rho=\rho\circ F .
\end{equation}
Moreover \(c_2(M_*/H^1_M(A))\le 3K_{\mathrm{tr}}\), where
\(K_{\mathrm{tr}}\) is the constant in Proposition~\ref{prop:dense}.
\end{proposition}

\begin{proof}
Write \(E_N=E|_N\), \(\nu_N=\psi\circ E_N\), and \(\nu_M=\psi\circ E\).
Then \(\nu_N=\nu_M|_N\) and \(\nu_M=\nu_N\circ F\). Both are faithful
normal semifinite weights by the argument at the beginning of
Subsection~\ref{sec:reduction}. As \(E_N\) is multiplicative on \(A\) and
\(A+A^*\) is weak-star dense in \(N\), Proposition~\ref{prop:dense}
applies \emph{inside \(N\)}. It gives
\begin{equation}\label{eq:internal}
 U:=H^1_N(A)=(B_0)_{\perp,N},\qquad
 N_*/U\ \text{satisfies \eqref{eq:main} with constant } K_{\mathrm{tr}} .
\end{equation}

\emph{The Hardy space in \(M_*\).}
Let \(J=F_*:N_*\to M_*\) and \(R:M_*\to N_*\) be restriction.
Both maps are contractions, \(RJ=\id_{N_*}\), and \(J\) is an isometry.
To prove \(H^1_M(A)=JU\), it suffices to check the products defining the
two Hardy spaces. The inclusion for the compatible weights
\(\nu_M=\nu_N\circ F\) is isometric on \(L^1\) and \(L^2\), preserves
products and adjoints, and on \(L^1(N)=N_*\) is precisely \(J\)
\cite[\S3, (3.5)--(3.6)]{AR}. In this realization the two weights have
the same implementing unitaries in the crossed product. Their positive
densities thus have the same imaginary powers. In the formula
\(j_\nu(a)=[a h_\nu^{1/2}]\), where \(h_\nu\) is the density of \(\nu\),
this identifies \(j_{\nu_N}(a)\) with \(j_{\nu_M}(a)\) for
\(a\in N\cap\mathfrak n_{\nu_N}\).
Since \(\nu_M|_N=\nu_N\), exactly the same \(a,b\) occur in
\eqref{eq:product} for the two ambients. Hence \(J\) sends the generating
products in \(N\) onto those in \(M\). Taking closed spans gives \(H^1_M(A)=JU\).

For \(x\in M\) and \(\rho\in U\) the dual pairing is
\(\langle J\rho,x\rangle=\rho(Fx)\). Since \(B_0\) is weak-star
closed in \(N\), \eqref{eq:internal} gives \(U^\perp=B_0\) in \(N\).
It follows that \((JU)^\perp=F^{-1}(B_0)\) in \(M\).
The subspace \(JU\) is norm closed, so preannihilation in \(M_*\)
proves \eqref{eq:ambient-denominator}.

\emph{Splitting the ambient quotient.}
Put \(K=\ker R\), with the norm inherited from \(M_*\).
Since \(JRf\) extends \(f|_N\) and \(f-JRf\) vanishes on \(N\), the map
\begin{equation}\label{eq:quotient-splitting}
 \Theta:M_*/JU \longrightarrow (N_*/U)\oplus_1 K,\qquad
 [f]\longmapsto \big([Rf],\,f-JRf\big)
\end{equation}
is well defined, since adding \(Ju\) changes \(Rf\) by \(u\) and
leaves \(f-JRf\) fixed. Its inverse is
\(([\rho],k)\mapsto[J\rho+k]\) because \(RJ=\id\) and \(Rk=0\).
The two components satisfy
\[
 \|[Rf]\|_{N_*/U}\le\|f\|_{M_*},\qquad
 \|f-JRf\|_{M_*}\le2\|f\|_{M_*}.
\]
Taking the infimum over representatives bounds
\(\|\Theta[f]\|_{(N_*/U)\oplus_1 K}\) by \(3\|[f]\|_{M_*/JU}\).
Conversely, \(\|J(\rho+u)+k\|_{M_*}\le\|\rho+u\|_{N_*}+\|k\|_{M_*}\)
for every \(u\in U\). Taking the infimum over \(u\) shows that the
inverse map is contractive.

For \(z_j=(y_j,k_j)\) in the direct sum, the Euclidean triangle
inequality gives
\[
 \left(\sum_j\|z_j\|_{(N_*/U)\oplus_1 K}^2\right)^{1/2}
 \le
 \left(\sum_j\|y_j\|_{N_*/U}^2\right)^{1/2}
 +\left(\sum_j\|k_j\|_{M_*}^2\right)^{1/2}.
\]
Apply \eqref{eq:internal} to the first family and
Lemma~\ref{lem:predual} to the second. The two sign averages add up to
the average of the direct-sum norm. Thus the sum has cotype constant
at most \(K_{\mathrm{tr}}\). For \(x_j\in M_*/JU\), use
\(z_j=\Theta x_j\) from \eqref{eq:quotient-splitting}. Contractivity of the inverse bounds the left side
of \eqref{eq:main} for the \(x_j\) by that for the \(z_j\), and the
bound for \(\Theta\) multiplies the sign average by at most three.
This gives \(c_2(M_*/H^1_M(A))\le 3K_{\mathrm{tr}}\).
\end{proof}

\begin{proof}[\textbf{Completion of the proof of Theorem~\ref{thm:main}}]
Set \(E=G\circ F\). Then \(E|_N=G\) and \(E\circ F=E\).
Proposition~\ref{prop:ambient}, applied to the algebra \(B\) of the
theorem with this choice of \(E\), gives \(c_2(M_*/H)\le 3K_{\mathrm{tr}}\).
With \(K_{\mathrm{tr}}=4\sqrt3\,(3+4\sqrt2)^2\) from
Proposition~\ref{prop:finite}, this proves~\eqref{eq:main}.
\phantomsection\label{proof:main-end}
\end{proof}

\section{Specializations of the Hardy quotient estimate}\label{sec:specializations}

\subsection{Triangular and trace-class-valued Hardy quotients}

Write \(S^1_d\) for \(M_d(\mathbb C)\) with the usual trace norm and
\(T^1_d\) for its upper triangular subspace. Let \(S^1\) and \(T^1\)
denote the corresponding trace class and upper triangular subspace on
\(\ell^2\). Write \(H^1(\T;S^1)\) for the closure of the analytic
polynomials in \(L^1(\T;S^1)\), and similarly for \(S^1_d\).

\begin{corollary}\label{cor:trace-applications}
The triangular and analytic quotients
\[
 S^1_d/T^1_d\qquad\text{and}\qquad L^1(\T;S^1_d)/H^1(\T;S^1_d)
\]
have cotype \(2\) with a bound independent of \(d\).
The same bound holds for \(S^1/T^1\) and \(L^1(\T;S^1)/H^1(\T;S^1)\).
\end{corollary}

\begin{proof}
In \(M_d(\mathbb C)\), taking the diagonal preserves the normalized
trace and is multiplicative on upper triangular matrices. Every matrix
is a sum of an upper triangular matrix and the adjoint of one.
Proposition~\ref{prop:finite} applies, and multiplying the normalized
trace norm by \(d\) leaves the cotype constant unchanged.

For matrix-valued functions use \(M=L^\infty(\T;M_d(\mathbb C))\)
with integrated normalized trace and take \(A\) to consist of matrices
whose entries belong to \(H^\infty(\T)\). The expectation
\(E(f)=\int_\T f\,dm\) takes values in the constant matrices and is
multiplicative on \(A\) by the constant-term formula for analytic
products. Matrix-valued trigonometric polynomials give weak-star density
of \(A+A^*\), and Fej\'er means approximate \(A\) in trace norm by
analytic polynomials. Thus the same bound holds for the quotient with
coefficients in \(S^1_d\).

Let \(p_d\) project onto the first \(d\) standard basis vectors in
\(\ell^2\). Compression \(a\mapsto p_dap_d\) and extension by zero are
contractions preserving triangularity, and their composition on the
finite corner is the identity. Each corner quotient therefore embeds
isometrically in \(S^1/T^1\). The same two maps act pointwise on circle
functions and preserve analytic polynomials and their closures, giving
isometric embeddings of the function-space quotients as well.
For \(a\in S^1\), \(\|p_dap_d-a\|_{S^1}\to0\) by finite-rank approximation.
For \(f\in L^1(\T;S^1)\) the corresponding convergence in \(L^1\)
follows by dominated convergence. The corner images are consequently
dense in both infinite-dimensional quotients. Approximating a finite
family in one common corner gives \eqref{eq:main} after passage to the
limit over \(d\).
\end{proof}

\subsection{The scalar circle quotient}

For \(A=H^\infty(\T)\subseteq L^\infty(\T)\), integration is the diagonal
expectation and \(H^1(A)=H^1(\T)\) by Fej\'er approximation. This gives
the cotype assertion of Bourgain's theorem. For the GT assertion, write \(Q:L^1(\T)\to X=L^1(\T)/H^1(\T)\) for the quotient map.
For scalar functions the row and column norms both equal
\(\int_\T(\sum_j|g_j|^2)^{1/2}\,dm\). Their sum norm \(\Snorm(g)\)
equals the same quantity by the triangle inequality. Since
\(\E_\varepsilon|\sum_j\varepsilon_jg_j(z)|
\le(\sum_j|g_j(z)|^2)^{1/2}\), \eqref{eq:quotient-lift} gives
\begin{equation}\label{eq:circle-lift}
 \inf_{Qg_j=x_j}\E_\varepsilon\Big\|\sum_j\varepsilon_j g_j\Big\|_{L^1(\T)}
 \le 4\sqrt3\,K_0^2\,\E_\varepsilon\Big\|\sum_j\varepsilon_j x_j\Big\|_X .
\end{equation}
This yields Pisier's lifting criterion for a GT-space of cotype \(2\)
\cite[Proposition~2.3]{HKK}. To see the criterion in its \(\ell^1\)
form, take a norm-one quotient map \(q:\ell^1\to L^1(\T)\) inducing the
given quotient norm, which exists by separability. Approximate the
finitely many \(g_j\) by simple functions on one finite partition with
sum of \(L^1\)-errors less than \(\delta\). The span of its normalized
indicators is an \(\ell^1\)-space and has a linear lifting through \(q\)
of norm at most two, obtained by lifting each indicator separately.
Lift each approximation error separately with norm at most twice its
\(L^1\)-norm. The resulting exact lifts of the \(g_j\) in \(\ell^1\)
have expected signed-sum norm at most
\(2\E_\varepsilon\|\sum_j\varepsilon_jg_j\|_{L^1(\T)}+4\delta\).
Taking the infimum over the lifts \(g_j\), applying \eqref{eq:circle-lift},
and letting \(\delta\downarrow0\)
gives the criterion for \(Qq\). Hence \(X\) has the GT property.

\subsection{Quotients by smaller subspaces}

A closed subspace \(K\subseteq X\) is locally complemented if some
\(\lambda<\infty\) has the following property. Every finite-dimensional
\(L\subseteq X\) admits \(T_L:L\to K\) with \(\|T_L\|_{L\to K}\le\lambda\) and
\(T_L k=k\) for \(k\in L\cap K\) \cite{Local}.

\begin{proposition}\label{prop:extension}
Under the hypotheses of Theorem~\ref{thm:main}, let \(Y\) be a closed
subspace of \(H\). If \(H/Y\) is locally complemented in \(M_*/Y\), then
\[
 M_*/Y \text{ has cotype } 2
 \quad\Longleftrightarrow\quad
 H/Y \text{ has cotype } 2 .
\]
\end{proposition}

\begin{proof}
Set \(X=M_*/Y\), \(K=H/Y\), and denote by
\(q:X\to M_*/H\) the natural quotient map. Its kernel \(K\) has the
norm inherited from \(X\), so \(c_2(K)\le c_2(X)\). By
Theorem~\ref{thm:main}, \(c_2(M_*/H)<\infty\).

Conversely, suppose \(c_2(K)<\infty\), and let \(\lambda\) bound the
local complementation maps. Fix \(x_1,\ldots,x_n\in X\) and \(\delta>0\).
Choose \(k_j\in K\) with
\(\|x_j-k_j\|_X\le\|qx_j\|_{M_*/H}+\delta\), and take
\(L=\operatorname{span}\{x_j,k_j:1\le j\le n\}\). Choose
\(T:L\to K\) fixing \(L\cap K\) with \(\|T\|_{L\to K}\le\lambda\).
Because \(Tk_j=k_j\),
\[
 \|x_j\|_X\le \|Tx_j\|_K+(1+\lambda)(\|qx_j\|_{M_*/H}+\delta).
\]
Take Euclidean norms over \(j\). Apply the first-moment cotype
inequality to \((Tx_j)\) in \(K\) and to \((qx_j)\) in \(M_*/H\).
Linearity of \(T\) on the common space \(L\) bounds the first
Rademacher average by \(\lambda\,\E_\varepsilon\|\sum_j\varepsilon_jx_j\|_X\);
contractivity of \(q\) bounds the second by
\(\E_\varepsilon\|\sum_j\varepsilon_jx_j\|_X\). Letting \(\delta\downarrow0\) gives
\[
 c_2(X)\le \lambda c_2(K)+(1+\lambda)c_2(M_*/H).
\]
This proves the converse.
\end{proof}

\section{Counterexamples}\label{sec:examples}

\subsection{Failure of weak-star density}
For any unital algebra \(A\) in finite trace, the product closure
\eqref{eq:product} is its trace-norm closure \([A]_1\), since the products
\(a^*b\) with \(a\in A^*\), \(b\in A\) exhaust \(A\). This remains
true when \(A+A^*\) is not weak-star dense.

\begin{proposition}\label{prop:realize}
There exist a fixed finite tracial von Neumann algebra \((M,\tau)\)
and a fixed Banach space \(Z\) of cotype \(2\) with the following
property. For every separable complex Banach space \(X\) there is a
unital weak-star closed algebra \(A_X\subseteq M\), with
\(D=A_X\cap A_X^*=\mathbb C1\), for which \(E(x)=\tau(x)1\) is
multiplicative on \(A_X\), \(A_X+A_X^*\) is not weak-star dense in
\(M\), and
\[
                   L^1(M,\tau)/[A_X]_1 \simeq X\oplus_1 Z .
\]
Here \(\simeq\) denotes a Banach space isomorphism.
\end{proposition}

\begin{proof}
First suppose \(X\ne0\). Choose increasing nonzero finite-dimensional
subspaces \(V_k\subseteq X\) with dense union, take a finite \(1/2\)-net
in each unit sphere, and list the nets in order as \((v_j)\), repeating
the first vector once. Define \(T:\ell^1\to X\) by
\(Tu=\sum_j u_jv_j\). Each \(y\in V_k\) has a finitely supported lift
\(u\) with \(Tu=y\) and \(\|u\|_{\ell^1}\leq2\|y\|_X\). Indeed, every
norm-one functional on \(V_k\) has modulus at least \(1/2\) at some
point of the net. By separation, the absolutely convex hull of that
finite net contains half the unit ball. To lift a general \(x\in X\),
choose \(y_k\in\bigcup_m V_m\) with \(\|x-y_k\|_X\leq2^{-k}\|x\|_X\).
The series with first term \(y_1\) and successive terms \(y_{k+1}-y_k\)
has summable norms. Lifting its terms gives an \(\ell^1\) preimage of
\(x\), proving surjectivity.

We also need \(\ker T\cap c_{00}\) dense in \(\ker T\), where \(c_{00}\)
is the space of finitely supported sequences. For \(u\in\ker T\) let
\(u^{(m)}\) be its truncation. Then \(Tu^{(m)}\to0\), and each such
vector belongs to some \(V_k\). Subtract from \(u^{(m)}\) a finitely
supported lift of \(Tu^{(m)}\) of norm at most \(2\|Tu^{(m)}\|_X\).
This gives the desired approximation by vectors in the kernel.
For \(X=0\), taking \(T=0\) gives both surjectivity and kernel density
directly.

Give \(\Omega=\{1,2,\ldots\}\) masses \(\mu_j=2^{-j}\), put
\(L^p=L^p(\Omega,\mu)\), and identify \(L^1\) isometrically with
\(\ell^1\) by \(Jf=(\mu_jf(j))_j\). Put
\[
 S=\{f\in L^\infty:TJf=0\},\qquad
 M=M_2(L^\infty),\qquad A_X=\mathbb C1+e_{12}S ,
\]
where \(e_{ij}\) are the constant matrix units and \(\tau\) is the
integral of normalized matrix trace. For \(\beta\in X^*\), the scalar
sequence \((\beta(Te_j))_j\) is bounded, hence belongs to
\(L^1(\Omega,\mu)\). Pairing against it shows that
\(f\mapsto\beta(TJf)\) is weak-star continuous on \(L^\infty\).
Thus \(S\) is weak-star closed. Kernel density gives
\([S]_1=J^{-1}(\ker T)\), since each finitely supported sequence is in
\(J(L^\infty)\). Consequently \(L^1/[S]_1\simeq X\).

The equality \(e_{12}^2=0\) makes \(A_X\) a unital algebra, and its
entry conditions are weak-star closed. Its diagonal is \(\mathbb C1\).
The faithful normal trace-preserving expectation \(E(x)=\tau(x)1\)
extracts the scalar part on \(A_X\) and is multiplicative there.
Both diagonal entries of each element of \(A_X+A_X^*\) are the same
scalar constant. This weak-star closed constraint excludes \(e_{11}\).
In fact the weak-star closure of \(A_X+A_X^*\) cannot be any von
Neumann algebra. For \(X\ne0\), \(T(e_1-e_2)=0\) gives a nonzero
\(s\in S\) with finite support, and for \(X=0\) one may take \(s=1\).
The closure contains \(e_{12}s\) and its adjoint, while their product
\(e_{11}|s|^2\) violates the diagonal constraint.

On \(2\times2\) matrices the normalized trace norm is equivalent to the
sum of the absolute values of the four entries. Integrating this
equivalence, separating the upper-right, lower-left and diagonal
entries, and taking quotients gives
\begin{equation}\label{eq:model-splitting}
 L^1(M,\tau)/[A_X]_1
 \simeq (L^1/[S]_1)\oplus_1 L^1\oplus_1
           \bigl((L^1\oplus_1 L^1)/\mathbb C(1,1)\bigr).
\end{equation}
Take the last two summands in \eqref{eq:model-splitting} for \(Z\). The quotient by
\(\mathbb C(1,1)\) is isomorphic to the hyperplane
\(\{(f,g):\int(f+g)\,d\mu=0\}\) by subtracting the appropriate multiple
of \((1,1)\). Thus \(Z\) is isomorphic to a subspace of a finite
\(\ell^1\)-sum of \(L^1\) spaces, which has cotype \(2\).
\end{proof}

\begin{example}[Prescribed least cotype]\label{ex:exact}
For each \(2<q<\infty\), take \(X=\ell^q\) in
Proposition~\ref{prop:realize}. The resulting quotient has cotype \(q\)
and fails cotype \(p\) for every \(2\leq p<q\). In particular \(q=4\)
gives a finite-cotype quotient failing cotype \(2\) while
condition \textup{(ii)} of Proposition~\ref{prop:ambient} holds.
\end{example}

\begin{proof}
For \(u_1,\ldots,u_n\in\ell^q\), comparison of scalar \(\ell^q\) and
\(\ell^2\) norms, followed by the scalar Khintchine inequality
\cite[\S6, (6.1)]{PX} in each coordinate and Minkowski's inequality, gives
\[
 \Big(\sum_j\|u_j\|_{\ell^q}^q\Big)^{1/q}
 \leq\Big\|\Big(\sum_j|u_j|^2\Big)^{1/2}\Big\|_{\ell^q}
 \leq K\,\E_\varepsilon\Big\|\sum_j\varepsilon_j u_j\Big\|_{\ell^q} .
\]
Since \(Z\) has cotype \(2\), it has cotype \(q\) as well, and so does
the finite direct sum. For the first \(n\) unit vectors of \(\ell^q\),
every signed sum has norm \(n^{1/q}\), whereas the left side of a
cotype \(p\) inequality is \(n^{1/p}\). Their ratio is unbounded for
\(p<q\). As the quotient contains an isomorphic copy of \(\ell^q\),
it fails all these cotypes. The same construction with \(X=c_0\)
even gives a quotient with no finite cotype, since the corresponding
signed sums of unit vectors in \(c_0\) all have norm one.
\end{proof}

\begin{example}[Generation without relative density]\label{ex:generation}
There is a finite tracial von Neumann algebra \(M\) and a weak-star
closed unital algebra \(A\subseteq M\) with \(W^*(A)=M\) for which
Proposition~\ref{prop:ambient}\textup{(ii)} holds with \(N=M\) and
\(F=\id_M\), but
\(L^1(M)/[A]_1\) has no finite cotype.
\end{example}

\begin{proof}
Let \(\Omega=\{-1,1\}^{\mathbb N}\) carry uniform product probability,
write \(r_j\) for its coordinate functions, and set
\[
 S=\{f\in L^\infty(\Omega):\E(fr_j)=0\ \text{for every }j\},\qquad
 M=M_2(L^\infty(\Omega)),\qquad A=\mathbb C1+e_{12}S .
\]
Let \(\tau\) integrate the normalized matrix trace. Each defining
functional of \(S\) is normal. As in Proposition~\ref{prop:realize},
\(A\) is weak-star closed, \(D=A\cap A^*=\mathbb C1\), and the faithful
normal trace-preserving expectation \(E(x)=\tau(x)1\) is multiplicative
on \(A\). The equal-diagonal constraint gives
\(\overline{A+A^*}^{\,w^*}\ne M\).

To verify generation, note that \(1\in S\), so \(W^*(A)\) contains
all constant matrix units. For \(s\in S\), multiplication of \(e_{12}s\)
by these matrix units then gives \(sI\in W^*(A)\). For each \(i\),
choose \(j,k\) so that \(i,j,k\) are distinct. Independence gives
\(r_jr_k,r_ir_jr_k\in S\). Their product is \(r_i\). Thus \(W^*(A)\)
contains every \(r_i 1\), and the coordinate functions generate
\(L^\infty(\Omega)\). Consequently \(W^*(A)=M\).

Let \(x_j=[2e_{12}r_j]\) in the quotient. Its representative has trace
norm one. The contraction \(r_je_{21}\) annihilates \(A\) in the trace
pairing and pairs to one with this representative, so \(\|x_j\|_{L^1(M,\tau)/[A]_1}=1\).
For fixed signs \(\varepsilon_1,\ldots,\varepsilon_n\),
\(g=\prod_{j=1}^n(1+\varepsilon_jr_j)\) is nonnegative with integral
one. Independence gives \(\E(gr_j)=\varepsilon_j\) for \(j\leq n\)
and \(0\) otherwise. Hence \(g-\sum_{j=1}^n\varepsilon_jr_j\in S\).
The signed sum \(\sum_{j=1}^n\varepsilon_jx_j\) thus has a lift
\(2e_{12}g\) of trace norm one. For finite \(q\), its cotype \(q\)
inequality would force \(n^{1/q}\) to remain bounded as \(n\to\infty\).

This example also shows why the condition on the cotype of \(H/Y\) in
Proposition~\ref{prop:extension} is necessary. Take as comparison algebra \(B\) all upper
triangular matrices over \(L^\infty(\Omega)\), with the full matrix
diagonal expectation. Then \(B+B^*=M\). Deleting the lower-left entry
is a bounded projection on \(L^1(M)\) onto \(H^1_M(B)\) and fixes
\(H^1_M(A)\) pointwise. It therefore induces a bounded projection
onto \(H^1_M(B)/H^1_M(A)\) in the ambient quotient. The cosets \(x_j\)
above all lie in that range, which consequently fails every finite
cotype even though it is complemented.
\end{proof}

\subsection{Failure of the GT property}
\label{sec:GT}
Recall that a bounded linear map \(T:X\to K\) into a Hilbert space \(K\)
is absolutely \(1\)-summing if some \(L<\infty\) satisfies
\begin{equation}\label{eq:summing}
  \sum_{j=1}^n\|Tx_j\|_K
  \le L\sup_{\varphi\in B_{X^*}}\sum_{j=1}^n|\varphi(x_j)|
\end{equation}
for all finite families in \(X\), where \(B_{X^*}\) is the closed unit
ball of the dual. For \(n\) orthonormal vectors in a Hilbert space the
supremum on the right is \(\sqrt n\), by Cauchy--Schwarz with equality
in the direction of their sum. Thus the identity on \(\ell^2\) fails
\eqref{eq:summing}, a special case of the Dvoretzky--Rogers theorem
\cite{DR}. We apply this observation to the matrix column construction
in \cite[\S1.4]{XuColumn}.

\begin{example}\label{ex:GT}
The spaces \(S^1/T^1\) and \(L^1(\T;S^1)/H^1(\T;S^1)\) each contain
an isometric copy of \(\ell^2\) which is the range of a contractive
projection. There is also a finite tracial
von Neumann algebra \(M\) with a maximal subdiagonal algebra \(A\) for
which \(L^1(M)/H^1(A)\) contains a complemented copy of \(\ell^2\).
All three quotients have cotype \(2\) and none is a GT-space.
\end{example}

\begin{proof}
Fix the first unit vector \(e_1\) of \(\ell^2\), let \(p\) project onto
\(\mathbb C e_1\), and write \(K=(1-p)\ell^2\). The contraction
\[
 R:S^1/T^1\to K,\qquad R[a]=(1-p)ae_1
\]
is well defined because an upper triangular operator sends \(e_1\)
into \(\mathbb C e_1\). A contractive right inverse is
\(Jv=[v e_1^*]\), where \(v e_1^*\) sends a vector with first
coordinate \(\xi_1\) to \(\xi_1v\) and has trace norm \(\|v\|_{\ell^2}\).
Thus \(J\) is an isometry and \(JR\) is a contractive projection.
Testing \(R\) on the images under \(J\) of \(n\) orthonormal vectors
would require \(n\le L\sqrt n\) in \eqref{eq:summing}.

For the function-space quotient, the map
\([f]\mapsto\widehat f(-1)=\int_\T z f(z)\,dm(z)\) is a contraction
onto \(S^1\), with contractive right inverse
\(a\mapsto[z\mapsto\overline z\,a]\). It is well defined because the
coefficient vanishes on analytic polynomials and hence on \(H^1(\T;S^1)\).
The column maps \(a\mapsto ae_1\) and \(v\mapsto v e_1^*\) exhibit
\(\ell^2\) as a contractively complemented subspace of \(S^1\)
\cite[\S1.4]{XuColumn}. Their composition with the Fourier coefficient
and its right inverse gives the same obstruction. Cotype \(2\) for the
two quotients follows from Corollary~\ref{cor:trace-applications}.

For a finite tracial example let \(R\) be the hyperfinite
\(\mathrm{II}_1\) factor with normalized trace \(\tau_R\).
Let \(M=M_2(R)\) have the product of the normalized matrix trace and
\(\tau_R\), and let \(A\) be the block upper triangular algebra.
The block diagonal expectation preserves this trace and is multiplicative
on \(A\), and \(A+A^*=M\). Hence \(A\) is finite subdiagonal and
maximal by \cite{Exel}. Extracting the lower-left entry gives an isometry
\[
 L^1(M)/H^1(A)\ \longrightarrow\ L^1(R,\tau_R)=R_*,
 \qquad [f]\longmapsto \tfrac12 f_{21}.
\]
Indeed, compression to that single entry is contractive in trace norm,
and deleting it leaves an upper triangular \(L^1\)-matrix. Such matrices
are precisely \(H^1(A)\), by approximating their entries by bounded
ones. The inverse sends \(b\) to the coset of the matrix with lower-left
entry \(2b\) and zeros elsewhere.
Oikhberg and Spinu \cite[Proposition~5.1 and its proof]{OS} show that
\(R_*\) contains a complemented copy of \(\ell^2\). The projection
onto this copy, followed by its isomorphism with \(\ell^2\), cannot be
absolutely \(1\)-summing, since composing it with the bounded inclusion
in the reverse direction gives the identity on \(\ell^2\).
Moreover \(R_*\) has cotype \(2\) by \cite[Corollary~5.8]{PX}.
\end{proof}

\section*{AI Declaration}
The authors used ChatGPT 6.2 Astra to assist with the
discussion and revision of mathematical arguments and
to improve the language of the manuscript. All incorporated
suggestions were critically reviewed, and the mathematical
content was independently verified by the authors, who
take full responsibility for the final manuscript.


\begin{thebibliography}{99}
\small\raggedright
\setlength{\itemsep}{3pt}
\bibitem{AR}
C.~Arhancet and Y.~Raynaud,
\href{https://doi.org/10.1016/j.jfa.2024.110424}{2-positive contractive
projections on noncommutative \(L^p\)-spaces},
\emph{J. Funct. Anal.} \textbf{286} (2024), no.~11, article~110424.

\bibitem{BX}
T.~N. Bekjan and Q.~Xu,
\href{https://jot.theta.ro/jot/archive/2009-062-001/2009-062-001-011.html}{Riesz and Szeg\H{o} type
factorizations for noncommutative Hardy spaces},
\emph{J. Operator Theory} \textbf{62} (2009), no.~1, 215--231.

\bibitem{Bourgain}
J.~Bourgain,
\href{https://doi.org/10.1007/BF02392189}{New Banach space properties
of the disc algebra and \(H^\infty\)},
\emph{Acta Math.} \textbf{152} (1984), 1--48.

\bibitem{Local}
J.~M.~F. Castillo, R.~Garc\'ia, A.~Defant, D.~P\'erez-Garc\'ia and
J.~Su\'arez, \href{https://doi.org/10.1017/S0305004111000533}{Local complementation
and the extension of bilinear mappings},
\emph{Math. Proc. Cambridge Philos. Soc.} \textbf{152} (2012), no.~1, 153--166.

\bibitem{Exel}
R.~Exel, \href{https://doi.org/10.2307/2374650}{Maximal subdiagonal algebras},
\emph{Amer. J. Math.} \textbf{110} (1988), no.~4, 775--782.

\bibitem{DR}
A.~Dvoretzky and C.~A. Rogers,
\href{https://doi.org/10.1073/pnas.36.3.192}{Absolute and unconditional
convergence in normed linear spaces},
\emph{Proc. Natl. Acad. Sci. USA} \textbf{36} (1950), no.~3, 192--197.

\bibitem{HKK}
M.~Hoffmann, N.~Kalton and T.~Kucherenko,
\href{https://doi.org/10.1016/j.jmaa.2003.10.048}{\(R\)-bounded approximating
sequences and applications to semigroups},
\emph{J. Math. Anal. Appl.} \textbf{294} (2004), no.~2, 373--386.

\bibitem{LX}
L.~Labuschagne and Q.~Xu,
\href{https://arxiv.org/abs/2506.06674}{An extension of Haagerup's reduction
theorem with applications to subdiagonal subalgebras of general von Neumann
algebras}, preprint, arXiv:2506.06674 (2025).

\bibitem{Lancien}
F.~Lancien,
\href{https://whjm.math.uzh.ch/vol20-1.html}{Generalization of Bourgain's
theorem about \(L^1/H^1\) for weak$^*$ Dirichlet algebras},
\emph{Houston J. Math.} \textbf{20} (1994), no.~1, 47--61.

\bibitem{OS}
T.~Oikhberg and E.~Spinu,
\href{https://doi.org/10.1112/blms/bdu102}{Ideals of operators on
\(C^*\)-algebras and their preduals},
\emph{Bull. Lond. Math. Soc.} \textbf{47} (2015), no.~1, 156--170.

\bibitem{Pisier}
G.~Pisier, \href{https://doi.org/10.1307/mmj/1029004601}{A simple proof of a
theorem of Jean Bourgain}, \emph{Michigan Math. J.} \textbf{39} (1992),
no.~3, 475--484.

\bibitem{PX}
G.~Pisier and Q.~Xu,
\href{https://doi.org/10.1016/S1874-5849(03)80041-4}{Non-commutative
\(L^p\)-spaces}, in \emph{Handbook of the Geometry of Banach Spaces},
vol.~2, North-Holland, Amsterdam, 2003, 1459--1517.

\bibitem{Rand}
N.~Randrianantoanina,
\href{https://doi.org/10.1017/S1446788700035953}{Hilbert transform associated with
finite maximal subdiagonal algebras},
\emph{J. Austral. Math. Soc. Ser.~A} \textbf{65} (1998), no.~3, 388--404.

\bibitem{XuColumn}
Q.~Xu, \href{https://doi.org/10.1215/S0012-7094-06-13135-6}{Operator-space
Grothendieck inequalities for noncommutative \(L_p\)-spaces},
\emph{Duke Math. J.} \textbf{131} (2006), no.~3, 525--574.
\end{thebibliography}
\end{document}